\documentclass[11pt,a4paper]{amsart}
\usepackage{geometry}
\usepackage{xcolor}
\usepackage{float}
\usepackage{verbatim}
\usepackage{graphics}
\usepackage[dvips]{graphicx}
\usepackage{amsfonts}
\usepackage{amsthm}
\usepackage{amssymb}
\usepackage{amssymb}
\usepackage{color}
\usepackage{tikz}
\usepackage{enumerate}
\usepackage{graphics}
\usepackage{hyperref}
\usepackage{subcaption}
\usetikzlibrary{patterns}
\usetikzlibrary{intersections,calc,angles,quotes}
\usetikzlibrary{arrows.meta}
\usetikzlibrary{decorations.markings}
\usepackage{microtype}

\usepackage{tikz}

\theoremstyle{plain}
\newtheorem{theorem}{Theorem}[section]
\newtheorem{lemma}[theorem]{Lemma}
\newtheorem{proposition}[theorem]{Proposition}
\newtheorem{corollary}[theorem]{Corollary}

\newtheorem{remark}[theorem]{Remark}
\newtheorem{problem}[theorem]{Problem}

\newcommand{\coloneqq}{\mathrel{\mathop:}=}
\numberwithin{equation}{section}

\newcommand{\HH}{\mathbb H}
\newcommand{\R}{\mathbb R}

\title[Quasiconformal Extension]{Quasiconformal extensions using the Farey tessellation}

\author{Jialin Fu, Xiaojun Hu, Lixin Liu and Weixu Su}

\address{Jialin Fu: School of Mathematics, Sun Yat-sen University, 510275 Guangzhou, China}
\email{fujlin5@mail2.sysu.edu.cn}

\address{Xiaojun Hu: School of Mathematics and Statistics, Hefei Normal University, 230601 Hefei, China}
\email{xiaojun605@163.com}

\address{Lixin Liu: School of Mathematics, Sun Yat-sen University, 510275 Guangzhou, China}
\email{mcsllx@mail.sysu.edu.cn}

\address{Weixu Su: School of Mathematics, Sun Yat-sen University, 510275 Guangzhou, China}
\email{suwx9@mail.sysu.edu.cn}

\date{\today}

\begin{document}

\begin{abstract}
For any quasisymmetric homeomorphism $h:\mathbb{T} \to\mathbb{T}$ of the unit circle, we construct an explicit quasiconformal extension of $h$ to the unit disk. The extension affinely stretches along the dual tree of the Farey tessellation and is filled with a variant of the Beurling-Ahlfors extension
in each complementary component. As an application, 
we give a new proof of \v{S}ari\'{c}'s characterization of  quasisymmetric homeomorphisms of the unit circle in terms of shear coordinates on the Farey tessellation.

\medskip


\medskip


\end{abstract}

\maketitle

\section{Introduction}\label{Sec1}

The aim of this paper is to solve the following problem, proposed by \v{S}ari\'{c}--Wang--Wolfram \cite{SWW2024}. 

\begin{problem}
\label{prob:extension}
Given any quasisymmetric homeomorphism $h:\mathbb{T} \to\mathbb{T}$ of the unit circle, construct an explicit quasiconformal extension of $h$ using the shear function associated with the Farey tessellation.
\end{problem}

Constructing quasiconformal extensions of quasisymmetric circle homeomorphisms is a classical problem in complex analysis and Teichm\"uller theory. The Beurling--Ahlfors extension \cite{BA1956} and the Douady--Earle extension \cite{DE1986} are classical examples. 

In hyperbolic geometry, Thurston \cite{Thurston1986} shows that every orientation-preserving homeomorphism of the circle extends to a left or right earthquakes,  and he shows that quasisymmetry can be characterized by boundedness of the earthquake measures. 
On the other hand, \v{S}ari\'{c} \cite{Saric2010,Saric2021}  characterizes 
quasisymmetry in terms of the shear function associated with the Farey tessellation. \v{S}ari\'{c}'s criterion only concerns the boundary map, which does not directly give a quasiconformal extension.

For each orientation-preserving circle homeomorphism $h$ with square-summable
diamond shears (such a condition implies that $h$ belongs to the Weil--Petersson class), \v{S}ari\'{c}, Wang, and Wolfram \cite[Theorem~5.5]{SWW2024} adapt a construction of
Kahn and Markovic~\cite{KM2008} to obtain 
 a quasiconformal extension $F\colon\mathbb{D}\to\mathbb{D}$ of $h$
whose Beltrami coefficient is square integrable with respect to hyperbolic
area. 

Recently, Hu and Liu~\cite{HL2026} give a partial answer to Problem~\ref{prob:extension}.
They give examples of quasisymmetric circle
homeomorphisms for which the extentions constructed by \v{S}ari\'{c}--Wang--Wolfram~\cite{SWW2024} 
fail to be quasiconformal.
Under an additional boundedness assumption on the shear function, they modify the Kahn--Markovic construction to obtain a quasiconformal extension of $h$ to the unit disk.

We solve Problem \ref{prob:extension} for any quasisymmetric homeomorphism $h:\mathbb{T} \to\mathbb{T}$ of the unit circle. The quasiconformal extension is explicit. 

\subsection{Main theorem}
Let $\mathbb{D}=\{z:|z|<1\}$ be the unit disk with the Poincar\'e metric
$$
\rho=\frac{2|dz|}{(1-|z|^{2})},
$$
and let $\mathbb{T}=\partial\mathbb{D}$ be the unit circle. An orientation-preserving homeomorphism $h:\mathbb{T}\to\mathbb{T}$ is \emph{quasisymmetric} if there is a constant $C\geq 1$ such that
$$
\frac{1}{C}\leq \frac{|h(I_{1})|}{|h(I_{2})|}\leq C
$$
for all adjacent arcs $I_{1},I_{2}\subset\mathbb{T}$ with the same arc length $|I_{1}|=|I_{2}|\leq\pi$. After composing with a M\"obius transformation, we may assume that $h$ fixes $-1,1,i$.

We shall also use the upper half-plane model $\mathbb{H}=\{z:\operatorname{Im}z>0\}$, whose ideal boundary is $\widehat{\mathbb{R}}=\mathbb{R}\cup\{\infty\}$. Let $\mathfrak{c}:\mathbb{D}\to\mathbb{H}$ be the Cayley map sending $(-1,1,i)$ to $(0,\infty,-1)$. Under $\mathfrak{c}$, a homeomorphism $h:\mathbb{T}\to\mathbb{T}$ corresponds to $\phi=\mathfrak{c}\circ h\circ\mathfrak{c}^{-1}$, which is an orientation-preserving homeomorphism of $\widehat{\mathbb{R}}$ fixing $0,\infty,-1$. In this model, quasisymmetry is equivalent to the existence of $Q\geq 1$ such that
$$
\frac{1}{Q}\leq \frac{\phi(x+t)-\phi(x)}{\phi(x)-\phi(x-t)}\leq Q
$$
for all $x\in\mathbb{R}$ and $t>0$. We call the least such $Q$ the \emph{quasisymmetry constant} of $\phi$.

\medskip

Let $\mathfrak{F}$ be the Farey ideal tessellation of $\mathbb{D}\cong \mathbb{H}$. Denote the vertex set and edge set of $\mathfrak{F}$ by $V$ and $E$, respectively. 
Let $\mathfrak{F}^{*}$ be the centered geodesic dual tree of  $\mathfrak{F}$. The complement $\mathbb{D}\setminus\mathfrak{F}^{*}$ is a disjoint union of cells. Each cell corresponds to a unique vertex $v$ of $\mathfrak{F}$. The precise definitions of $\mathfrak{F}$, $\mathfrak{F}^{*}$ and the cells $C_{v}$ will be given in Section \ref{Sec2}.

Following Kahn--Markovic \cite{KM2008} and  \v{S}ari\'{c}--Wang--Wolfram \cite{SWW2024}, we can associate any circle homeomorphism $h:\mathbb{T}\to\mathbb{T}$ with a 
shear function 
$$s_h : E \to \mathbb{R}$$
and a
natural map 
$$T_h : \mathfrak{F}^{*} \to \mathfrak{F}^{*}_h.$$ 
The shear function $s_h$ measures the displacement of ideal triangles under the action of $h$. There is an ideal tessellation $\mathfrak{F}_h$ of $\mathbb{D}$ associated with $s_h$. Let $\mathfrak{F}^{*}_h$ denote the centered geodesic dual tree of $\mathfrak{F}_h$. We call $T_{h}$ a \emph{dual-tree stretch map}, because it 
maps geodesic edges of $\mathfrak{F}^{*}$ to geodesic edges of $\mathfrak{F}^{*}_h$ and stretches the hyperbolic length of the geodesic edges
linearly.

With the above terminology, we can state our main result as follows. 

\begin{theorem}\label{thm:main}
Let $h:\mathbb{T}\to\mathbb{T}$ be a  quasisymmetric homeomorphism. Then there exists an explicit quasiconformal extension of $h$
$$F:\mathbb{D}\longrightarrow\mathbb{D}$$
satisfying
\begin{enumerate}
    \item  When restricted to $\mathfrak{F}^{*}$, $F = T_h.$
    \item On each cell of the complement $\mathbb{D}\setminus\mathfrak{F}^{*}$, $F$ is a variant of the Beurling--Ahlfors extension.
    \item The  maximal dilatation 
of $F$ is bounded by a constant depending on the quasisymmetric constant
of $h$ (or $\phi=\mathfrak{c}\circ h\circ\mathfrak{c}^{-1}$).
\end{enumerate}
\end{theorem}


On each edge of the centered geodesic dual tree, the extension in
Theorem~\ref{thm:main} agrees with the hyperbolic arclength stretch
defined by \v{S}ari\'{c}, Wang, and Wolfram~\cite{SWW2024}.

The proof relies on the following observation.
We show that, in normalized graph coordinates, the stretch on each cell
boundary induces a quasisymmetric map of the real line, with a
quasisymmetry constant depending only on the uniform fan bound. Then
we apply the Beurling--Ahlfors extension in these coordinates 
to construct quasiconformal extension on each cell.
By gluing
the resulting cell maps along the dual tree, we obtain a global quasiconformal
extension.

\subsection{Characterization of quasisymmetry}
 \v{S}ari\'{c} \cite{Saric2010,Saric2021} found a criterion for quasisymmetry in terms of the shear function. 
Given any orientation-preserving homeomorphism $h:\mathbb{T}\to\mathbb{T}$, we denote $s=s_h$. Fix a vertex $v$ of $\mathfrak{F}$. The \emph{fan} at $v$ is the set of all Farey edges incident to $v$, denoted by
$$\operatorname{fan}(v)=\left(e_i\right)_{i\in\mathbb{Z}},$$ where the edges are arranged in counterclockwise order. 

\begin{theorem}[\v{S}ari\'{c}'s criterion]\label{thm:saric}
The shear function $s:E\to\mathbb{R}$ is induced by a quasisymmetric homeomorphism $h:\mathbb{T}\to\mathbb{T}$ if and only if there exists $M\geq1$ such that for every  vertex $v$ of $\mathfrak{F}$, the shear function restricted to   $\operatorname{fan}(v)=(e_i)_{i\in\mathbb{Z}}$ satisfies 

\begin{equation}\label{equ:saric}
\frac{1}{M}\leq e^{s(e_n)}\frac{1+e^{s(e_{n+1})}+\cdots+e^{s(e_{n+1})+\cdots+s(e_{n+k})}}{1+e^{-s(e_{n-1})}+\cdots+e^{-s(e_{n-1})-\cdots-s(e_{n-k})}}\leq M 
\end{equation}
for all $n\in\mathbb{Z}$ and integers $k\geq 0$, where both the numerator and the denominator are taken to be $1$ when $k=0$.
\end{theorem}

In our proof of Theorem \ref{thm:main}, we actually used only the condition \eqref{equ:saric} to confirm that the extension $F$ is quasiconformal. As a result, we obtain a new proof of Theorem \ref{thm:saric}. Note that the original proofs of  \v{S}ari\'{c} \cite{Saric2010,Saric2021} are by contradiction, using either the Douady--Earle extension or a normal family argument.


\subsection{Organization of the paper}
The proof of Theorem~\ref{thm:main} combines hyperbolic geometry of the centered dual tree with interpolation of the Beurling--Ahlfors extension on each cell. 

In Section \ref{Sec2}, we introduce the notion of Farey tessellation and its centered geodesic dual tree. We also recall
\v{S}ari\'{c}'s criterion on quasisymmetry.
In Section \ref{Sec3}, we sketch the construction of the dual-tree stretch map $T_h$ for a given orientation-preserving homeomorphism $h:\mathbb{T} \to \mathbb{T}$. The key observation is that, by assuming \v{S}ari\'{c}'s condition \eqref{equ:saric}, the restriction of $T_h$ on the boundary of each cell is uniformly quasisymmetric in normalized fan coordinates.
In Section \ref{Sec4}, we construct the extension on each cell, which is glued to $T_h$. We prove Theorem~\ref{thm:main} by explicitly computing the quasiconformal dilatation.

\subsection*{Acknowledgements} 
The work is partially supported by NSFC No: 12371076, 12631004, and 12626205.

 \subsection*{Declaration of AI Use}
The authors used AI only to  check for typos and prepare a figure in TikZ.

\section{Farey tessellation and shears}\label{Sec2}
This section reviews definitions and basic results about the Farey tessellation, shears, and the construction of centered geodesic dual trees. We refer to  \cite{SWW2024}
for further background. 

\subsection{The Farey tessellation}

An \emph{ideal triangulation} of $\mathbb{D}$ is a partition of $\mathbb{D}$ into ideal triangles, whose vertices lie on $\mathbb{T}=\partial\mathbb{D}$ and whose edges are infinite hyperbolic geodesics joining pairs of vertices. For distinct $a,b\in\mathbb{T}$, we write $(a,b)$ for the hyperbolic geodesic joining $a$ and $b$.

The \emph{Farey tessellation} $\mathfrak{F}$ is 
a standard {ideal triangulation} of $\mathbb{D}$ constructed as follows. Start with the ideal triangle $\Delta_{0}$ with vertices $\{-1,1,i\}$. Reflect $\Delta_{0}$ along its three edges, then reflect the images along their edges, and continue inductively. The resulting ideal triangulation is denoted by $\mathfrak{F}$. Its vertices are
$$
V=\mathfrak{c}^{-1}(\mathbb Q\cup \{\infty\}),
$$
which is dense in $\mathbb{T}$. 
In the upper half-plane model (by identifying $\mathbb{D}$ with $\mathbb{H}$ using the Cayley map), the vertices of $\mathfrak{F}$ are exactly $\mathbb{Q}\cup\{\infty\}$, and two vertices $p/q$ and $r/s$ are joined by an edge if and only if $|ps-qr|=1$. Note that the tessellation is invariant under the action of $\mathrm{PSL}(2,\mathbb{Z})$ on $\mathbb{H}$.

A \emph{quad} is an ideal quadrilateral formed by two adjacent Farey triangles. If $e=(a,c)$ is the diagonal of a quad $Q$ with vertices $a,b,c,d$ in counterclockwise order, then the \emph{shear} of $Q$ along $e$ is defined by 
$$
s(Q,e)=\log\operatorname{cr}(a,b,c,d),
\qquad
\operatorname{cr}(a,b,c,d)=\frac{(b-a)(d-c)}{(c-b)(d-a)}.
$$
Geometrically, $s(Q,e)$ is the signed hyperbolic distance on $e$ between the orthogonal projections of $b$ and $d$. Every quad in the Farey tessellation has  zero shear along its diagonal.

\subsection{Shear functions}\label{section:fans}
Let $h:\mathbb{T}\to\mathbb{T}$ be an orientation-preserving circle homeomorphism. Then $h$ naturally acts on $\mathfrak{F}$, by taking each vertex $v\in V$ to $h(v)$ and each Farey edge $e=(a,b)$ to the hyperbolic geodesic joining $h(a)$ and $h(b)$. We denote such an action by $h_*$. The image $\mathfrak{F}_h=h_*(\mathfrak{F})$ defines an ideal triangulation of $\mathbb{D}$.

For a Farey quad $Q$ around $e$ (the diagonal), let $h_*(Q)$ be the corresponding quad in $\mathfrak{F}_{h}$. The \emph{shear} of $h$ on $e$ is given by
$$
s_{h}(e)=s(h_*(Q),h_*(e)).
$$
We call 
$$s_h: E\to \mathbb{R}$$
the \textit{shear function} of $h$.

Given a vertex $v\in V$, the \emph{fan} at $v$ is the set of all Farey edges having $v$ as a common endpoint. We write
$$
\operatorname{fan}(v)=(e_{n})_{n\in\mathbb{Z}},
$$
with the vertices arranged in counterclockwise order.

We consider the upper half-plane model and identify  
$h$ with $\phi=\mathfrak{c}\circ h\circ\mathfrak{c}^{-1}$.
To normalize our discussion, for a given vertex $v\in V$, we shall choose a source M\"obius map $A_{v}$ taking $v$ to $\infty$ and the edges in $\operatorname{fan}(v)$ to $(n,\infty)$, $n\in\mathbb{Z}$. Similarly, we choose a target M\"obius map $B_{v}$ such that $B_{v}(h(v))=\infty$. Set
\begin{equation}\label{eq:fan-normalization}
H_v=B_{v}\circ h\circ A_{v}^{-1},\qquad
a_{n}=H_v(n).
\end{equation}
Here $a_{n}$ is strictly increasing and $a_{n}\to\pm\infty$ as $n\to\pm\infty$. With the above normalization, the \emph{shears} along $\operatorname{fan}(v)$ can be defined by
\begin{equation*}\label{eq:shear}
s_{h}(e_n)=\log\frac{a_{n+1}-a_{n}}{a_{n}-a_{n-1}}.
\end{equation*}
Substituting this formula into \eqref{equ:saric}, we see that the middle expression reduces to
$$
\frac{\displaystyle\sum_{j=0}^{k}(a_{n+j+1}-a_{n+j})}
{\displaystyle\sum_{j=0}^{k}(a_{n-j}-a_{n-j-1})}
=\frac{a_{n+k+1}-a_n}{a_n-a_{n-k-1}}.
$$
Thus, replacing $k+1$ by $k$, we see that \v{S}ari\'{c}'s condition is equivalent to
\begin{equation}\label{eq:interval-condition}
  \frac{1}{M}
  \leq \frac{a_{n+k}-a_n}{a_n-a_{n-k}}
  \leq M,
\end{equation}
for all $n\in\mathbb Z$ and integers $k\geq 1$.

\subsection{The centered geodesic dual tree and cells}
Let $\mathfrak{F}$ be the Farey tessellation. 
The \emph{centered geodesic dual tree} $\mathfrak{F}^{*}$ of $\mathfrak{F}$ is defined as follows. Its vertices are the centers of the ideal triangles in $\mathfrak{F}$. Two vertices are joined by an edge exactly when the corresponding triangles share a Farey edge. Each edge is taken to be the hyperbolic geodesic segment between the two centers. Since $\mathfrak{F}$ is an ideal triangulation of $\mathbb{D}$, $\mathfrak{F}^{*}$ is an embedded, locally finite tree in $\mathbb{D}$.

The complement $\mathbb{D}\setminus\mathfrak{F}^{*}$ is a disjoint union of simply connected domains. Each such domain is called a \emph{cell}. The closure of a cell contains exactly one Farey vertex $v\in V$. The cell corresponding to $v$ is denoted by $C_{v}$. The boundary of $C_{v}$ is a chain of dual edges passing through the centers of the Farey triangles incident to $v$.

Similar to the construction of $\mathfrak{F}^*$, we can take the centers of the ideal triangles in $\mathfrak{F}_{h}$ and define a centered geodesic dual tree 
by connecting the centers of adjacent triangles with 
hyperbolic geodesics. Denote such a centered geodesic dual tree by $\mathfrak{F}_{h}^*$.

\section{Stretch maps between dual trees}\label{Sec3}
Throughout this section, we shall use the upper half-plane model and identify $h$ with $\phi=\mathfrak{c}\circ h\circ\mathfrak{c}^{-1}$.
We assume that the shear function $s_h$ satisfies \eqref{equ:saric}. 

We  define the stretch map
$$
T_h\colon \mathfrak F^*\to \mathfrak F_h^*
$$
as follows.
It maps the center of each triangle  in $\mathfrak F$ to the center of the corresponding triangle in 
$\mathfrak F_h$, and for each geodesic segment 
in $\mathfrak F^*$ connecting a pair of centers,
$T_h$ maps such a geodesic segment to the geodesic segment connecting the corresponding pair of centers.
Moreover, $T_h$ stretches the hyperbolic length of each geodesic segment
linearly.

Now we fix a vertex $v\in V$. 
As before,
we denote the corresponding cell in $\mathbb{H}\setminus  \mathfrak F^*$ by $C_v$. 
The fan at $v$, denoted by $\operatorname{fan}(v)$, decomposes $C_v$ into a disjoint union of geodesic triangles, with $v$ as their common vertex. 
Denote by  $C_{h(v)}$ the cell component in $\mathbb{H}\setminus \mathfrak F^*_h$ corresponding to $h(v)$. 
We have the boundary correspondence 
$$T_h: \partial C_v\to \partial C_{h(v)}.$$

\subsection{The two boundary graphs}
 We choose a M\"obius map $A_{v}$ that takes $v$ to $\infty$ and transforms  $\operatorname{fan}(v)$ to $\operatorname{fan}(\infty)=\{(n,\infty)\}$.
 Denote $C_\infty = A_v(C_v)$. 
The center of the triangle with vertices $\{n,n+1,\infty\}$ is $$z_{n}=n+\frac12+i\frac{\sqrt3}{2}.$$ The geodesic joining $z_{n-1}$ to $z_{n}$ is an arc of the circle of radius $1$ centered at $n$. For $x\in [n-\frac12,n+\frac12]$, define $$\varphi(x)=\sqrt{1-(x-n)^{2}}.$$ 
Thus the cell $C_\infty$ is given by 
$$
C_\infty=\{x+iy:y>\varphi(x)\}.
$$
It is clear that $\varphi(x)$ is real analytic, except at $x=n\pm \frac12$. A direct calculation yields 
\begin{equation}\label{eq:source-bounds}
\frac{\sqrt3}{2}\leq \varphi\leq 1,\qquad
\operatorname{Lip}(\varphi)\leq L_0:=\frac{1}{\sqrt3}.
\end{equation}

Define $$I_{n}=\{\left(x,\varphi(x)\right) : x\in [n-\frac12,n+\frac12]\}.$$ 
On the interior of $I_{n}$, the hyperbolic arc length element is
\begin{equation}\label{eq:source-arclength}
ds=\frac{\sqrt{1+\varphi'(x)^{2}}}{\varphi(x)}\,dx=\frac{dx}{\varphi(x)^{2}}.
\end{equation}

Similarly, we choose a M\"obius map $B_{v}$ that takes $h(v)$ to $\infty$. We use the same notation as in
\eqref{eq:fan-normalization}. Recall that $H_v=B_{v}\circ h\circ A_{v}^{-1}$ and
$a_n=H_v(n)$. By abuse of notation, we 
use $H_v$ to denote $B_{v}\circ T_h \circ A_{v}^{-1}$.
Denote $\Omega_v=B_v(C_{h(v)})$
and $J_n=H_v(I_n)$. The geodesic arc $J_n$ has endpoints
\begin{equation*}
w_{n-1}=a_{n}-\frac{\rho_n}{2}+i\frac{\sqrt3\rho_n}{2},\qquad
w_{n}=a_{n}+\frac{\lambda_n}{2}+i\frac{\sqrt3 \lambda_n}{2},
\end{equation*}
where $\rho_n=\lambda_{n-1}=a_n-a_{n-1}, \lambda_n=a_{n+1}-a_n$.

\bigskip
\bigskip

	\begin{figure}[htbp]
		\centering
\providecommand{\FareyCellStretchScale}{2.3}
\begin{tikzpicture}[
  scale=\FareyCellStretchScale, >=stealth,
  color=black, line cap=round, line join=round,
  every node/.style={font=\small,inner sep=1.8pt},
  fc axis/.style={->,line width=.38pt},
  fc guide/.style={dash pattern=on 2pt off 2.2pt,line width=.34pt},
  fc chain/.style={line width=.55pt},
  fc edge/.style={line width=1.65pt},
  fc end/.style={circle,inner sep=0pt,minimum size=4.6pt,fill=black},
  fc quarter/.style={circle,inner sep=0pt,minimum size=4.7pt,
    draw=black,fill=white,line width=.8pt},
  fc mid/.style={rectangle,rotate=45,inner sep=0pt,minimum size=4.5pt,
    fill=black},
  fc region/.style={font=\large},
  fc detail/.style={font=\footnotesize}
]
  \pgfmathsetmacro{\rootThree}{sqrt(3)}

  \def\fareyMarks#1#2#3#4{%
    \foreach \fraction/\markStyle in
      {.25/fc quarter,.5/fc mid,.75/fc quarter}{%
      \pgfmathsetmacro{\halfTan}{%
        exp((1-\fraction)*ln(tan(#3/2))+\fraction*ln(tan(#4/2)))}
      \pgfmathsetmacro{\realPart}{#1+(#2)*(1-\halfTan^2)/(1+\halfTan^2)}
      \pgfmathsetmacro{\imagPart}{2*(#2)*\halfTan/(1+\halfTan^2)}
      \node[\markStyle] at (\realPart,\imagPart) {};
    }}

  \def\fareyGray{15}
  \def\fareyShadow#1#2{%
    \foreach \j in {36,...,1}{%
      \pgfmathsetmacro{\fcRise}{0.82*\j/36}%
      \pgfmathsetmacro{\fcBlack}{\fareyGray*((37-\j)/36)^1.6}%
      \fill[black!\fcBlack] #1
        {[shift={(0,{2.18*\fcRise})},yscale={1-\fcRise}]
         -- #2} -- cycle;
    }}

  \begin{scope}
    \fareyShadow
      {(-1,1) arc (90:60:1) arc (120:60:1) arc (120:90:1)}
      {(1,1) arc (90:120:1) arc (60:120:1) arc (60:90:1)}
    \draw[fc guide] (0,0) -- (0,1);
    \draw[fc chain] (-1,1) arc[start angle=90,end angle=60,radius=1];
    \draw[fc chain] (.5,{\rootThree/2}) arc[start angle=120,end angle=90,radius=1];
    \draw[fc edge] (-.5,{\rootThree/2}) arc[start angle=120,end angle=60,radius=1];
    \fareyMarks{0}{1}{120}{60}
    \node[fc end,label=below left:$z_{n-1}$] at (-.5,{\rootThree/2}) {};
    \node[fc end,label=below right:$z_n$] at (.5,{\rootThree/2}) {};
    \node[fc region] at (0,2.10) {$C_\infty$};
    \node[fc detail] at (0,1.83) {$z=x+iy,\quad y>\phi(x)$};
    \draw[fc axis] (-1.04,0) -- (1.08,0) node[right] {$x$};
    \draw[line width=.43pt] (0,-.024) -- (0,.024);
    \node[below=1pt] at (0,0) {$n$};
    \node[fc detail] at (0,-.36) {$\ell_{\mathrm{hyp}}(I_n)=\log 3$};
  \end{scope}

  \draw[->,line width=.8pt] (1.21,1.92) -- (2.04,1.92)
    node[midway,above=2pt] {$F_v$};

  \begin{scope}[shift={(3.24,0)}]
    \fareyShadow
      {(-1,1) arc (90:60:1) arc (150:90:\rootThree)
       arc[start angle=120,end angle={acos(-.25)},radius=2]}
      {(1.5,{sqrt(15)/2}) arc[start angle={acos(-.25)},end angle=120,radius=2]
       arc (90:150:\rootThree) arc (60:90:1)}
    \draw[fc guide] (0,0) -- (0,{sqrt(2)});
    \draw[fc chain] (-1,1) arc[start angle=90,end angle=60,radius=1];
    \draw[fc chain] (1,\rootThree)
      arc[start angle=120,end angle={acos(-.25)},radius=2];
    \draw[fc edge] (-.5,{\rootThree/2})
      arc[start angle=150,end angle=90,radius=\rootThree];
    \fareyMarks{1}{\rootThree}{150}{90}
    \node[fc end,label=below left:$w_{n-1}$] at (-.5,{\rootThree/2}) {};
    \node[fc end,label=below right:$w_n$] at (1,\rootThree) {};
    \node[fc region] at (-.27,2.10) {$\Omega_v$};
    \node[fc detail] at (-.27,1.83) {$w=u+iv,\quad v>\psi(u)$};
    \draw[fc axis] (-1.04,0) -- (1.57,0) node[right] {$u$};
    \draw[line width=.43pt] (0,-.024) -- (0,.024);
    \node[below=1pt] at (0,0) {$a_n$};
    \node[fc detail] at (.23,-.36) {$\ell_{\mathrm{hyp}}(J_n)=\ell_n$};
  \end{scope}
\end{tikzpicture}
\caption{The map $F_v$ carries the boundary edge $I_n$ of $C_\infty$
      to the edge $J_n$ of $\Omega_v$. The heavy arcs are hyperbolic
      geodesic segments. The target is drawn in the coordinate $w=u+iv$.}
\label{fig:arcs}
\end{figure}
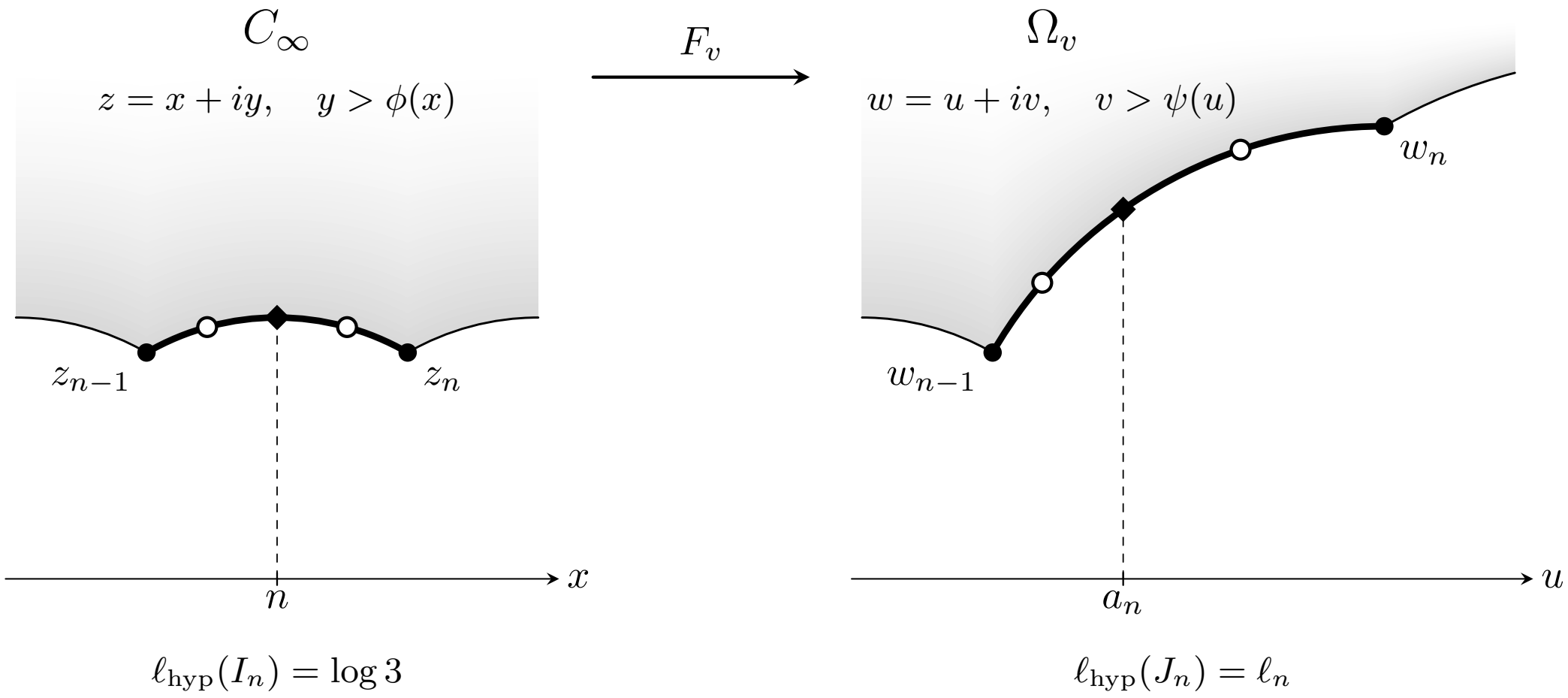

\begin{lemma}\label{lem:graph-geometry}
The cell $\Omega_{v}$ is 
$$\{(u,v) : v> \psi(u) \},$$
where $\psi:\mathbb{R}\to(0,\infty)$ is a Lipschitz function with
\begin{equation}\label{eq:target-graph}
\operatorname{Lip}(\psi)\leq L_{M}\coloneqq\frac{2M-1}{\sqrt3}.
\end{equation}
For each geodesic segment $J_n$, we have 
\begin{align}\label{eq:target-bounds}
\frac{\sqrt3}{2(M+1)}\left(\rho_n+\lambda_n\right) &\leq \psi(u)\leq \left(\rho_n+\lambda_n\right), \nonumber
\\
\log 3 &\leq \ell_n \leq E_{M}\coloneqq\operatorname{arcosh}\left(\frac{1+2(M+M^{-1})}{3}\right),
\end{align}
where  $\ell_n$ denotes the hyperbolic length of $J_n$. 
\end{lemma}
\begin{proof}
Fix $n$. Set $\rho=\rho_n, \lambda=\lambda_n$ and $S=\rho_n+\lambda_n$. After translating $a_{n}$ to $0$, we may assume that the circle containing the arc $J_n$ has center $\lambda-\rho$ and radius
$R=\sqrt{\lambda^{2}-\lambda\rho+\rho^{2}}.$ 
Moreover, its hyperbolic length is  
$$\ell=\log \frac{\rho+\lambda+R}{\rho+\lambda-R}=\log \frac{S+R}{S-R}.$$
See \v{S}ari\'{c}-Wang-Wolfram \cite[Lemma 5.1]{SWW2024}.
This yields
\begin{align*}
\cosh \ell &=\cosh \left( \log \frac{S+R}{S-R} \right) =\frac12 \left( \frac{S+R}{S-R} +\frac{S-R}{S+R} \right)
\\
&=\frac{1+2\left(\frac{\rho}{\lambda} +\frac{\lambda}{\rho} \right)}{3}.
\end{align*}

By condition \eqref{eq:interval-condition}, we have $$2\leq\frac{\rho}{\lambda}+\frac{\lambda}{\rho}\leq M+M^{-1}.$$ Hence $$\log 3\leq\ell\leq E_{M}.$$

On the other hand, since the endpoints of  $J_n$ have real parts $-\rho/2,\lambda/2$ and heights $\sqrt{3}\rho/2,\sqrt{3}\lambda/2$ respectively, $J_n$ is given by the graph
$$
\psi(u)=\sqrt{R^{2}-(u-(\lambda-\rho))^{2}},\qquad -\frac\rho2\leq u\leq \frac\lambda2.
$$

The function $\psi$ is positive on $[-\rho/2,\lambda/2]$, with 
\[
\psi'(u)=
-\frac{u-(\lambda-\rho)}
{\psi(u)}
, \qquad \psi''(u)=\frac{-R^2}{\psi(u)^3}<0.
\] This implies that the minimum of $\psi$ is attained at one of the endpoints. Thus $$\psi(u)\ge \frac{\sqrt{3}}2\min\{\rho,\lambda\}.$$ Since  $M^{-1}\leq\lambda/\rho\leq M$, we conclude that
$$
\frac{\sqrt{3}}{2(M+1)}S\le \psi(u)\le R\le S.
$$

By explicit computation, we have 
$$\psi'\left(-\frac{\rho}{2}\right)=\frac{2 \frac \lambda\rho-1}{\sqrt{3}},
\qquad
\psi'\left(\frac{\lambda}{2}\right)
=\frac{1-2 \frac\rho\lambda}{\sqrt{3}}.
$$
Since $\psi'(u)$ is strictly decreasing on the given interval and $M^{-1}\leq\lambda/\rho\leq M$, by taking $L_{M}=\frac{2M-1}{\sqrt3}$, we obtain 
$$|\psi'(u)|\leq L_M.$$

The above estimate holds for all $J_n$, with constants independent of the choice of $n$. This shows 
\eqref{eq:target-graph}.

\end{proof}

\subsection{The horizontal coordinate of the stretch map}
Consider the stretch map $w=H_v(z): \partial C_\infty \to \partial \Omega_v$. 
Write $z=x+i\varphi(x)$ and 
$$H_v(z)= \alpha(x)+ i \beta(x).$$
Note that  $\alpha$ is strictly increasing.

\begin{lemma}\label{lem:alpha-derivative}
For $x\in(n-\frac12,n+\frac12)$, we have 
\begin{equation*}
c_{M}(\rho_n+\lambda_n)\leq\alpha'(x)\leq C_{M}(\rho_n+\lambda_n),
\end{equation*}
where
\begin{equation*}
c_{M}=\frac{\sqrt3}{2(M+1)\sqrt{1+L_{M}^{2}}},\qquad
C_{M}=\frac{4E_{M}}{3\log 3},
\end{equation*}
and $E_M$ is defined as in Lemma \ref{lem:graph-geometry}.
\end{lemma}

\begin{proof}
Note that the hyperbolic arc-length element
on $I_n$ is $\frac{dx}{\varphi(x)^2}$ and the 
 hyperbolic arc-length element
on $J_n$ is $$\frac{\sqrt{1+\psi'(u)^2}}{\psi(u)} du.$$
On each $I_n$, the stretch factor of $H_v$  is $\frac{\ell_n}{\log 3}$, so
$$\frac{\sqrt{1+\psi'(\alpha(x))^2}}{\psi(\alpha(x))} \alpha'(x) = \frac{\ell_n}{\log 3} \frac{1}{\varphi(x)^2}.$$

Thus
\begin{equation}\label{eq:alpha-prime-formula}
\alpha'(x)=\frac{\ell_n}{\log 3}\frac{\psi(\alpha(x))}{\sqrt{1+\psi'(\alpha(x))^{2}}}\frac{1}{\varphi(x)^{2}}.
\end{equation}

Since $|\psi'|\leq L_M$, we have
$$
\frac{1}{\sqrt{1+L_M^2}}
\leq
\frac{1}{\sqrt{1+\psi'(\alpha(x))^2}}\leq 1.
$$
Combining \eqref{eq:source-bounds} and Lemma \ref{lem:graph-geometry}  with \eqref{eq:alpha-prime-formula}, we obtain
\begin{align*}
\alpha'(x) &\geq \frac{\sqrt3}{2(M+1)}(\rho_n+\lambda_n) \frac{1}{\sqrt{1+L_M^2}}\\
&=c_M(\rho_n+\lambda_n),
\end{align*}
and
\begin{align*}
\alpha'(x)&\leq\frac{E_M}{\log3}(\rho_{n}+\lambda_n)\frac43\\
&=C_M(\rho_{n}+\lambda_n).
\end{align*}
This completes the proof.

\end{proof}

Note that  $\alpha$ is locally bi-Lipschitz.

\begin{lemma}\label{lem:PL-interpolation}
Suppose $(a_{n})_{n\in\mathbb{Z}}$ satisfies \eqref{eq:interval-condition}. Let $P: \mathbb{R}\to \mathbb{R}$ be the piecewise affine map with $P(n)=a_{n}$. Then $P$ is quasisymmetric, with quasisymmetry constant bounded by
\begin{equation}\label{eq:AM}
A_M=\max\{M^{4},M(1+M)^{2}\}.
\end{equation}
\end{lemma}

\begin{proof}
We can write $P$ as
$$
P(x)=a_n +(x-n)(a_{n+1}-a_n),\quad \forall  \   x\in [n,n+1]. 
$$ 
Hence $P'(x)=a_{n+1}-a_n$ for $x\in (n,n+1)$. For any $0<t<2$, the interval $[x-t,x+t]$ meets the interiors of at most five consecutive unit intervals. Let $d_{\mathrm{min}}$ and $d_{\mathrm{max}}$,  respectively,  denote the minimum and maximum of the slopes of $P$ on these intervals. Integrating over $[x,x+t]$ and $[x-t, x]$, we have 
\begin{align*}
    td_{\mathrm{min}}&\leq P(x+t)-P(x)=\int^{x+t}_xP'(s)\mathrm{d}s\leq td_{\mathrm{max}},
    \\
     td_{\mathrm{min}}&\leq P(x)-P(x-t)=\int^{x}_{x-t}P'(s)\mathrm{d}s\leq td_{\mathrm{max}}.
\end{align*}
Then
$$
\frac{1}{M^4}\leq \frac{P(x+t)-P(x)}{P(x)-P(x-t)}\leq \frac{d_{max}}{d_{min}}\leq M^4.
$$

Now for any $t\geq 2$, we take $m=\lfloor x\rfloor$ and $k=\lfloor t\rfloor\geq 2$. By monotonicity, we have 
$$
\frac{P(x+t)-P(x)}{P(x)-P(x-t)}
\leq\frac{a_{m+k+2}-a_{m}}{a_{m}-a_{m-k+1}}.
$$

For positive integers $j$, denote $\delta_{m}(j)=a_{m+j}-a_{m}$. Applying \eqref{eq:interval-condition} at the integer center $m+j$ shows $\delta_{m}(2j)\leq(1+M)\delta_{m}(j)$. Note that $k+2\leq 4(k-1)$. Then 
\begin{align*}
    \delta_m(k+2)&\leq \delta_m(4(k-1))\leq (M+1) \cdot \delta_m(2(k-1)) 
    \\
    &\leq (M+1)^2\cdot \delta_m(k-1).
\end{align*}
As  a result, 
$$
\frac{P(x+t)-P(x)}{P(x)-P(x-t)} \leq (M+1)^2 \frac{a_{m+k-1}-a_{m}}{a_{m}-a_{m-k+1}}\leq M(M+1)^2.
$$

For the lower bound, let $\widetilde P(x)=-P(-x)$. Since the sequence $(-a_{-n})_{n\in\mathbb Z}$ also satisfies \eqref{eq:interval-condition}, applying the above upper bound to $\widetilde P$ at $-x$ gives
$$
\frac{P(x)-P(x-t)}{P(x+t)-P(x)}
=\frac{\widetilde P(-x+t)-\widetilde P(-x)}{\widetilde P(-x)-\widetilde P(-x-t)} \leq M(1+M)^2.
$$
This proves the lemma.
\end{proof}

Now we combine the previous lemmas to demonstrate the quasisymmetry of the horizontal coordinate $\alpha$.

\begin{proposition}\label{prop:alpha-QS}
The horizontal coordinate $\alpha$ is $Q_{M}$-quasisymmetric, where
    \begin{equation}\label{eq:QM}
    Q_M=A_M\,\frac{C_M}{c_M}.
    \end{equation}

\end{proposition}

\begin{proof}
Let $P$ be the piecewise affine map defined in  Lemma \ref{lem:PL-interpolation} with $P(n)=a_n$, and set
$$
b(x)=\frac12\bigl(P(x-\tfrac12)+P(x+\tfrac12)\bigr).
$$ 
Fix $x\in\mathbb R$ and $t>0$. Applying the quasisymmetry inequalities for $P$ at $x-\frac12$ and $x+\frac12$, we obtain
\begin{equation*}
    \begin{aligned}
    A_M^{-1}\left(P\left(x-\frac12\right)-P\left(x-t-\frac12\right)\right)
    &\leq P\left(x+t-\frac12\right)-P\left(x-\frac12\right)\\
    &\leq A_M\left(P\left(x-\frac12\right)-P\left(x-t-\frac12\right)\right),
    \end{aligned}
\end{equation*}
and
\begin{equation*}
    \begin{aligned}
    A_M^{-1}\left(P\left(x+\frac12\right)-P\left(x-t+\frac12\right)\right)
    &\leq P\left(x+t+\frac12\right)-P\left(x+\frac12\right)\\
    &\leq A_M\left(P\left(x+\frac12\right)-P\left(x-t+\frac12\right)\right).
    \end{aligned}
\end{equation*}
Adding these two inequalities and dividing by $2$ yields
$$
A_M^{-1}\bigl(b(x)-b(x-t)\bigr)\leq b(x+t)-b(x)\leq A_M(b(x)-b(x-t)).
$$
Hence $b$ is $A_M$-quasisymmetric.

For $x\in(n-\frac12,n+\frac12)$, we have $$b(x)=\frac{1}{2}(a_{n-1}+a_n)+\frac{1}{2}(\rho_n+\lambda_n)\left( x-n+\frac12 \right).$$ Thus 
$$b'(x)=\frac{\rho_n+\lambda_n}{2}>0.$$
Applying Lemma \ref{lem:alpha-derivative}, we have 
$$
2c_M b'(x)\le \alpha'(x)\le 2C_M b'(x).
$$
For any $x<y$ in $\mathbb R$, by integration, we obtain
$$
2c_M\bigl(b(y)-b(x)\bigr)
\le \alpha(y)-\alpha(x)
\le 2C_M\bigl(b(y)-b(x)\bigr).
$$

For any $t>0$, applying these bounds to $[x-t,x]$ and $[x,x+t]$ and using the $A_M$-quasisymmetry of $b$, we have
$$
\frac{c_M}{A_M C_M}\le
\frac{\alpha(x+t)-\alpha(x)}{\alpha(x)-\alpha(x-t)} \le
\frac{A_M C_M}{c_M}.
$$
This proves that $\alpha$ is $Q_M$-quasisymmetric.

\end{proof}

\begin{corollary}
    The boundary stretch 
$H_v: \partial C_\infty \longrightarrow\partial \Omega_v
$
is uniformly quasisymmetric in the Euclidean metrics of the two graphs (with quasisymmetry constant depending only on $M$). In their intrinsic hyperbolic arc-length metrics, $H_v$ is bi-Lipschitz with constant $E_M/\log 3$.
\end{corollary}

\begin{proof}
Any Lipschitz graph $x \mapsto x+i f(x)$ is bi-Lipschitz to 
its horizontal projection, with constant $\sqrt{1+\operatorname{Lip}(f)^2}$. 
Using this fact for $\varphi$ and $\psi$, together with Proposition \ref{prop:alpha-QS}, proves the first statement.   

The second statement follows from \eqref{eq:target-bounds}.
\end{proof}

\subsection{Explicit formulas for the boundary functions}
The boundary functions admit explicit expressions in terms of $(a_n)$. For each $n\in\mathbb Z$, set
\begin{equation*}\label{eq:explicit-data}
\begin{aligned}
\xi_{n}&=a_{n}+\lambda_{n}-\rho_{n}, & R_{n}&=\sqrt{\lambda_{n}^{2}-\lambda_{n}\rho_{n}+\rho_{n}^{2}},
\\
\sigma_{n}^{-}&=\operatorname{arsinh}\left(\frac{\rho_{n}-2\lambda_{n}}{\sqrt3\rho_{n}}\right), &
\sigma_{n}^{+}&=\operatorname{arsinh}\left(\frac{2\rho_{n}-\lambda_{n}}{\sqrt3\lambda_{n}}\right).
\end{aligned}
\end{equation*}
For $x\in [-1/2+n,n+1/2]$, the unit-speed hyperbolic parametrization of $I_n$ is given by
$$s=\operatorname{artanh}(x-n),$$
whose endpoint values are $\pm\frac12\log 3$. 

On the other hand, the target graph is
\begin{equation*}\label{eq:g-explicit}
\psi(u)=\sqrt{R_{n}^{2}-(u-\xi_{n})^{2}} \qquad 
u\in\left[a_n-\frac{\rho_n}{2},a_n+\frac{\lambda_n}{2}\right].
\end{equation*}
It  has the unit-speed hyperbolic parametrization
$$
u(s)=\xi_n+R_n\tanh s,
\qquad
v(s)=\frac{R_n}{\cosh s},
\qquad
\forall \  s\in[\sigma_n^-, \sigma_n^+].
$$

Affine stretching in arc-length gives the following formula on $I_n$:
\begin{equation*}
\alpha(x)=\xi_{n}+R_{n}\tanh\theta_{n}(x),\qquad
\beta(x)=\frac{R_{n}}{\cosh\theta_{n}(x)},
\end{equation*}
where 
$$
\theta_{n}(x)=\sigma_{n}^{-}+\frac{\operatorname{artanh}(x-n)+\frac12\log 3}{\log 3}(\sigma_n^+-\sigma_n^-).
$$

\section{The extension and the proof of Theorem \ref{thm:main}}\label{Sec4}

\subsection{The cell extension}
For a $Q$-quasisymmetric homeomorphism $f:\mathbb{R}\to\mathbb{R}$, we define
$$\mathcal{E}_f(x+iy)=U(x,y)+iV(x,y),$$
where
\begin{equation*}
\begin{aligned}
U(x,y)&=\frac12\int_{0}^{1}[f(x+ty)+f(x-ty)]\,dt,\\
V(x,y)&=\int_{0}^{1}[f(x+ty)-f(x-ty)]\,dt.\\
\end{aligned}
\end{equation*}
This is the Beurling--Ahlfors extension of $f$, normalized  so that it fixes the identity map
\cite{lehto1987}. 

\begin{lemma}\label{lem:BA}
Let $f:\mathbb{R}\to\mathbb{R}$ be a $Q$-quasisymmetric homeomorphism. Then $\mathcal{E}_f$ is a 
quasiconformal extension of $f$ to  the upper half-plane, with quasiconformal dilatation  at most $4Q$. If $f$ is locally Lipschitz, then $\mathcal E_f$ is locally Lipschitz up to every finite boundary point.
\end{lemma}
\begin{proof}
    It is proved by Beurling and Ahlfors \cite{BA1956} that $\mathcal{E}_f$ is a quasiconformal extension of $f$. It follows from Lehtinen \cite[Theorem 1]{Lehtinen1983} that the extension $\mathcal E_f$ has maximal dilatation at most $4Q$.
    If $f$ is locally Lipschitz, then $\mathcal{E}_f$ is locally Lipschitz up to every finite boundary point.

    For the last assertion, near a finite boundary point all arguments lie in a fixed compact interval. If $f$ has Lipschitz constant $L$, then for any $(x_1,y_1)$ and 
    $(x_2,y_2)$, the difference of either average
$\int_{0}^{1}f(x\pm ty)\,dt$ at $(x_1,y_1)$ and 
    $(x_2,y_2)$ is bounded by $L\left( |x_1-x_2|+|y_1-y_2|\right)$.
    Taking their sum and difference gives the assertion. 
\end{proof}

Given a Lipschitz function $g:\mathbb{R}\to\mathbb{R}$, we define
\begin{equation*}
\Phi_{g}(x+iy)=x+i(g(x)+y),\qquad y>0.
\end{equation*}
Then $\Phi_{g}$ is a bi-Lipschitz homeomorphism from $\mathbb{H}$ onto the region above the graph of $g$, extending continuously to the boundary. In fact, the differential of $\Phi_g$ exists almost everywhere and is given by 
$$
D\Phi_{g}=
\begin{pmatrix}
1 & 0\\
g'(x) & 1
\end{pmatrix}.
$$

Assume that $\operatorname{Lip}(g)\leq L$. Since $(\Phi_g)_x=1+ig'(x)$ and $(\Phi_g)_y=i$, we have 
$$
(\Phi_g)_z=1+\frac{ig'(x)}{2}, \quad (\Phi_g)_{\bar{z}}=\frac{ig'(x)}{2}.
$$
So the Beltrami coefficient of $\Phi_g$ satisfies 
$$
|\mu_g|=\frac{|g'(x)|}{\sqrt{g'(x)^2+4}}\leq \frac{L}{\sqrt{L^2+4}}.
$$
Consequently, its maximal dilatation is bounded by
$$
K(\Phi_g)=\frac{1+\|\mu_g\|_\infty}{1-\|\mu_g\|_\infty}\leq \left(\frac{\sqrt{L^{2}+4}+L}{2}\right)^{2}:=N(L).
$$

Now we consider the graph stretch map 
$H_v: \partial C_\infty \to \partial\Omega_v$
that is constructed in Section \ref{Sec3}.
Recall that both $\partial C_\infty$ and $\partial \Omega_v$ are parametrized by the graphs determined by the Lipschitz functions
$\varphi$ and $\psi$, respectively. 
By adapting $\Phi_g$ to $g=\varphi$ and  $g=\psi$, we obtain 
$\Phi_\varphi: \mathbb{H} \to C_\infty$
and $\Phi_\psi: \mathbb{H} \to \Omega_v$, 
both of which are bi-Lipschitz homeomorphisms with constants depending on $M$.

\begin{proposition}\label{prop:cell-extension}
For the source and target cells $C_\infty,\Omega_{v}$ defined above, let
\begin{equation*}
F_{v}=\Phi_{\psi}\circ \mathcal{E}_{\alpha}\circ\Phi_{\varphi}^{-1}:C_\infty\longrightarrow\Omega_{v}.
\end{equation*}
Then $F_{v}$ is a quasiconformal homeomorphism. It extends to the boundary and satisfies
\begin{equation}\label{eq:cell-boundary}
F_{v}(x+i\varphi(x))=H_v(x+i\varphi(x)).
\end{equation}
Furthermore, $F_v$ is locally Lipschitz up to the boundary and its maximal dilatation is bounded by
\begin{equation}\label{eq:KM}
K(M)\coloneqq 4Q_{M}N(L_{0})N(L_{M}),
\end{equation}
with the constants defined in \eqref{eq:source-bounds}, \eqref{eq:target-graph}, \eqref{eq:AM} and \eqref{eq:QM}.
\end{proposition}

\begin{proof}
By Proposition \ref{prop:alpha-QS}, $\alpha$ is $Q_M$-quasisymmetric. This together with Lemma~\ref{lem:BA} implies that $\mathcal{E}_\alpha$ is a quasiconformal homeomorphism of $\mathbb{H}$ onto itself with maximal dilatation bounded by $4Q_{M}$. Furthermore, $\Phi_\varphi^{-1}:C_\infty\to\mathbb H$ and $\Phi_\psi:\mathbb H\to\Omega_v$ are orientation-preserving bi-Lipschitz homeomorphisms satisfying
$$
K(\Phi_\varphi^{-1})=K(\Phi_\varphi)\leq N(L_0),
\qquad
K(\Phi_\psi)\leq N(L_M).
$$
Thus $F_v$ is a quasiconformal homeomorphism between $C_\infty$ and $\Omega_v$
with
$$
K(F_v)
\leq K(\Phi_\psi)\,K(\mathcal E_\alpha)\,K(\Phi_\varphi^{-1})
\leq 4Q_{M}N(L_M)N(L_0)
= K(M).
$$
Each factor extends continuously to its finite boundary. Since $E_\alpha|_{\mathbb R}=\alpha$ and $\beta=\psi\circ\alpha$, we have
\begin{eqnarray*}
F_v (x+i\varphi(x))
&=& \Phi_\psi(\alpha(x))
=\alpha(x)+i\psi(\alpha(x)) \\
&=& \alpha(x)+i\beta(x)
=H_v (x+i\varphi(x)),
\end{eqnarray*}
which proves \eqref{eq:cell-boundary}. 

Finally, $\alpha$ is locally Lipschitz on $\mathbb{R}$. By Lemma~\ref{lem:BA}, $\mathcal{E}_\alpha$ is locally Lipschitz up to every finite boundary point. Composing with the bi-Lipschitz maps $\Phi_\varphi^{-1}$ and $\Phi_\psi$ gives the corresponding local Lipschitz property for $F_v$. 

\end{proof}

\subsection{Gluing the cell extensions}
Let $h:\mathbb{T}\to \mathbb{T}$ be an orientation-preserving homeomorphism.
We identify $\mathbb{D}$ with $\mathbb{H}$
through the Cayley map and 
$h$ with $\phi=\mathfrak{c}\circ h\circ\mathfrak{c}^{-1}$.

For each $v\in V$, 
we choose M\"obius transformations $A_{v}$ and 
$B_{v}$ that take the cells $C_v$ and $C_{h(v)}$ to $C_\infty$ and $\Omega_v$ respectively.
On  $C_{v}$, we define
\begin{equation*}
F_{h}|_{C_{v}}=B_{v}^{-1}\circ F_{v}\circ A_{v}.
\end{equation*}
On the centered dual tree $\mathfrak{F}^{*}$, we set $F_{h}=T_{h}$.

\begin{theorem}\label{thm:gluing}
Let $h:\mathbb{T}\to \mathbb{T}$ be an orientation-preserving homeomorphism such that the shear function $s_h$ satisfies \eqref{equ:saric}.
 Then the above definitions give a quasiconformal homeomorphism $$F_{h}:\mathbb{D}\to\mathbb{D},$$
with quasiconformal dilatation bounded by the constant $K(M)$
defined by \eqref{eq:KM}.
\end{theorem}

\begin{proof}
By Proposition~\ref{prop:cell-extension}, the map $F_{v}$ on the cell $C_{\infty}$ extends continuously to $\partial C_{\infty}$, and it agrees with the stretch map $T_{h}$ after conjugation by $A_{v}$ and $B_{v}^{-1}$. Hence $F_{h}|_{C_{v}}$ extends continuously to $\partial C_{v}$ and coincides with $T_{h}$ on $\partial C_v$. 
If two cells, say $C_v, C_{v'}$, share a dual edge, then the two boundary values of 
$F_{v}$ and $F_{v'}$
on that edge agree with $T_{h}$. 
Thus $F_{h}$ is well defined.

Next, we confirm that $F_{h}$ is a homeomorphism. Each cell $C_{v}$ is mapped bijectively onto $C_{h(v)}$, and $T_{h}$ maps $\mathfrak{F}^{*}$ bijectively onto $\mathfrak{F}^{*}_{h}$. Since the cells together with the dual tree form a partition of $\mathbb{H}$, the map $F_{h}$ is bijective.
It is obvious that $F_{h}$ is continuous
on the complement of $\mathfrak{F}^{*}$. At a point $p\in \mathfrak{F}^{*}$, we can choose a sufficiently small neighborhood of $p$ meeting only finitely many cells and their incident arcs on the dual tree. This neighborhood is partitioned by the cell decomposition into finitely many pieces. Since $F_{h}$ is uniformly continuous on each piece, $F_{h}$ is continuous at $p$.
The same argument shows that $F_{h}^{-1}$ is continuous.
We conclude that $F_{h}$ is a homeomorphism.
The map $F_h$ is orientation preserving because its
restriction to every cell is orientation preserving.

By Proposition~\ref{prop:cell-extension}, $F_{h}\in W_{\operatorname{loc}}^{1,\infty}$ outside the tree $\mathfrak{F}^{*}$. 
Now consider a point $p\in \mathfrak{F}^{*}$.  Let $B$ be a sufficiently small closed Euclidean ball
around $p$, which is compactly contained in $\mathbb{D}$. Only finitely many cells and their incident arcs on the dual tree intersect with $B$. For each such cell, say $C_v$, Proposition~\ref{prop:cell-extension}
provides a Lipschitz bound 
for $F_h$ on $\overline{C_v\cap B}$
(note that M\"obius conjugations do not affect the Lipschitz continuity).  Thus  
$F_{h}$ is Lipschitz on $B$. As a result, 
$F_{h}\in W_{\operatorname{loc}}^{1,\infty}(\mathbb{D})$.

Outside the tree $\mathfrak{F}^{*}$, Proposition~\ref{prop:cell-extension} and conformal invariance give the analytic quasiconformal condition
$$
\|DF_{h}\|^{2}\leq K(M)\operatorname{Jac}(F_{h})
$$
almost everywhere. Since the tree has measure zero, the same inequality holds
almost everywhere on $\mathbb{D}$. 
This together with $F_{h}\in W_{\operatorname{loc}}^{1,\infty}(\mathbb{D})$
implies that $F_{h}$ satisfies  the analytic definition of
quasiconformality. In particular,
\begin{equation}\label{eq:mu-bound}
K(F_h)\leq K(M)<\infty.
\end{equation}
\end{proof}

\begin{proof}[Proof of Theorem~\ref{thm:main}]
Theorem \ref{thm:gluing} shows that $h$ admits a quasiconformal extension $F_h: \mathbb{D}\to \mathbb{D}$ such that its restriction to $\mathfrak{F}^{*}$ is $T_h$. We have 
the dilatation bound  \eqref{eq:mu-bound}.

Any quasiconformal homeomorphism of $\mathbb{D}$ onto itself extends to a quasisymmetric map on the boundary. It remains to check that the boundary extension of $F_h$ equals $h$. 
In fact, by our construction,  $F_{h}(v)=h(v)$. Since the set of Farey vertices $V$ is dense in $\mathbb{T}$, the boundary extension of $F_{h}$ equals $h$ everywhere.
\end{proof}

\bibliography{ref}
\bibliographystyle{plain}
\end{document}